\documentclass[10pt,a4paper,reqno]{amsart}

\usepackage[a4paper,margin=2.5cm]{geometry}
\usepackage{amsmath,amssymb,amsthm,mathtools}
\usepackage{booktabs}
\usepackage{xcolor}
\definecolor{linknavy}{RGB}{0,45,114}
\usepackage[colorlinks=true,linkcolor=black,citecolor=black,urlcolor=linknavy]{hyperref}

\theoremstyle{plain}
\newtheorem{theorem}{Theorem}[section]
\newtheorem{lemma}[theorem]{Lemma}
\newtheorem{proposition}[theorem]{Proposition}
\newtheorem{corollary}[theorem]{Corollary}

\theoremstyle{definition}
\newtheorem{definition}{Definition}[section]
\newtheorem{remark}{Remark}[section]

\DeclareMathOperator{\Cay}{Cay}
\DeclareMathOperator{\Gal}{Gal}
\DeclareMathOperator{\Stab}{Stab}
\DeclareMathOperator{\trdeg}{trdeg}
\DeclareMathOperator{\Span}{Span}
\DeclareMathOperator{\RePart}{Re}

\title[UNIFORM MIXING ON CIRCULANT GRAPHS]{INSTANTANEOUS UNIFORM MIXING ON CIRCULANT GRAPHS}
\author{Xiwang Cao, Gaojun Luo}
\address{School of Mathematical Science, Nanjing University of Aeronautics and Astronautics}
\email{xwcao@nuaa.edu.cn, gaojun\_luo@nuaa.edu.cn}

\begin{document}

\begin{abstract}
We study instantaneous uniform mixing of continuous-time quantum walks on simple undirected circulant graphs. We prove that every simple undirected circulant graph admitting instantaneous uniform mixing is integral, that is, every eigenvalue of its adjacency matrix is an integer. As a consequence, a simple undirected circulant graph on at least two vertices admits instantaneous uniform mixing if and only if it is isomorphic to $K_2$, $K_3$, $C_4$, or $K_4$, and we determine all mixing times for each of these graphs. In particular, $C_3$ and $C_4$ are the only cycles admitting instantaneous uniform mixing. The proof combines Fourier autocorrelation identities and Schanuel's theorem for complex exponentials to extract a monic common polynomial factor with unit constant term, which is then ruled out by analyzing the local cyclotomic Galois action at an exact prime-power divisor of the order.
\end{abstract}

\maketitle
\markboth{INTEGRALITY AND UNIFORM MIXING ON CIRCULANT GRAPHS}{INTEGRALITY AND UNIFORM MIXING ON CIRCULANT GRAPHS}

\section{Introduction}

Let $X$ be a simple undirected graph on $n \ge 2$ vertices with adjacency matrix $A$. The \emph{continuous-time quantum walk} on $X$ is governed by the unitary transition matrix $U(t) = \exp(\mathrm{i}tA)$ for $t \in \mathbb{R}$. If the walk starts at a vertex $u$, then the probability of observing it at a vertex $v$ at time $t$ is $|U(t)_{u,v}|^2$. Continuous-time quantum walks were introduced by Farhi and Gutmann \cite{farhi1998} in the study of decision trees. Their algorithmic power was demonstrated by Childs, Farhi, and Gutmann \cite{childs2002} and by Childs et al.\ \cite{childs2003}, who proved an exponential black-box speedup over classical algorithms.

Unlike an ergodic classical random walk, the unitary evolution $U(t)$ on a finite graph is quasi-periodic and does not converge to a stationary distribution as $t \to \infty$. Two notions of uniform mixing have therefore been investigated in the quantum setting. The graph $X$ admits \emph{average uniform mixing} if the Ces\`aro limit $\lim_{T \to \infty} \frac{1}{T}\int_0^T |U(t)_{u,v}|^2\,\mathrm{d}t$ equals $1/n$ for all vertices $u, v$ of $X$. Adamczak et al.\ \cite{adamczak2007,adamczak2003} showed that no abelian circulant graph on $n > 2$ vertices achieves an exact uniform time-averaged distribution, while Lo et al.\ \cite{lo2006} studied time-averaged $O(1/n)$-uniformity on circulants and their join and Cartesian-product bunkbeds. Godsil \cite{godsil2013} subsequently introduced the average mixing matrix and proved that $K_2$ is the unique connected simple graph admitting average uniform mixing.

The second notion, introduced by Moore and Russell \cite{moore2002}, requires uniformity at a single instant. The graph $X$ admits \emph{instantaneous uniform mixing} (often simply called \emph{uniform mixing}) if there exists a time $t > 0$ such that $|U(t)_{u,v}|^2 = 1/n$ for all vertices $u, v$ of $X$. Equivalently, $\sqrt{n}\,U(t)$ is a complex Hadamard matrix. A weaker asymptotic variant, \emph{$\varepsilon$-uniform mixing}, requires that for every $\varepsilon > 0$ there exist a time $t > 0$ at which every transition probability differs from $1/n$ by at most $\varepsilon$; see \cite{adamczak2003,gmr2017}. Note that on any regular graph, replacing $\exp(\mathrm{i}tA)$ by $\exp(-\mathrm{i}tA)$ or replacing $A$ by the Laplacian or signless Laplacian only conjugates entries or multiplies $U(t)$ by a scalar of modulus one, leaving all transition probabilities unchanged \cite{ahmadi2003,monterde2026}.

Moore and Russell \cite{moore2002} proved that the $d$-dimensional hypercube $Q_d$ admits instantaneous uniform mixing at time $t = \pi/4$. Ahmadi, Belk, Tamon, and Wendler \cite{ahmadi2003} proved that a complete graph $K_n$ ($n \ge 2$) admits instantaneous uniform mixing if and only if $n \in \{2, 3, 4\}$, and that among all balanced complete multipartite graphs, the only examples are $K_2$, $K_3$, $C_4$, and $K_4$. Best, Kliegl, Mead-Gluchacki, and Tamon \cite{best2008} observed that a Cartesian product $X \mathbin{\square} Y$ mixes uniformly at time $t$ if and only if both $X$ and $Y$ mix uniformly at time $t$. Using this property, they proved that the Hamming graph $H(d, q)$ admits instantaneous uniform mixing if and only if $q \in \{2, 3, 4\}$, and they analyzed matching-augmented hypercubes and bunkbed graphs.

A systematic algebraic framework via association schemes was developed by Chan \cite{chan2011,chan2020}, Mullin \cite{mullin2013}, and Godsil, Mullin, and Roy \cite{gmr2017}. Chan \cite{chan2011} classified the parameter sets of primitive strongly regular graphs whose Bose--Mesner algebra contains a complex Hadamard matrix. In \cite{chan2020}, Chan established eigenvalue inequalities that exclude uniform mixing across the entire Bose--Mesner algebra of $H(d, q)$ for $q \ge 5$, characterized uniform mixing on folded cubes, halved cubes, folded halved cubes, and Doob graphs, and constructed distance-regular cubelike graphs mixing at arbitrarily small times $\pi/2^k$. Building on \cite{chan2011} and \cite{mullin2013}, Godsil, Mullin, and Roy \cite{gmr2017} characterized uniform mixing on primitive strongly regular graphs in terms of regular symmetric Hadamard matrices and proved that any bipartite graph on $n$ vertices admitting uniform mixing satisfies $4\mid n$, with $n$ a sum of two squares in the regular case. While most known examples are regular, Godsil and Zhan \cite{gz2017} discovered the first infinite family of irregular graphs admitting instantaneous uniform mixing, namely the Cartesian powers of the claw $K_{1,3}$, which have irrational eigenvalues $\pm\sqrt{3}$ and mix at time $2\pi/(3\sqrt{3})$. Open problems on uniform mixing and root-of-unity properties of $U(t)$ were surveyed by Coutinho and Guo \cite{coutinho2024}. Necessary conditions for local uniform mixing and local $\varepsilon$-uniform mixing on general weighted and unweighted graphs were established by Monterde \cite{monterde2023,monterde2026}, who proved that local uniform mixing requires quasi-sedentariness, excluded twin vertices for $n \ge 5$, and showed that almost all trees and planar graphs contain vertices failing local $\varepsilon$-uniform mixing. Related mixing phenomena have also been studied on edge-weighted complete multipartite graphs by Carlson et al.\ \cite{carlson2007}, in discrete-time quantum walks by Zhan \cite{zhan2025}, and in oriented or chiral continuous-time quantum walks by Godsil and Zhang \cite{godsilzhang2024}, Sin \cite{sin2025}, and Levine et al.\ \cite{levine2026}.

On Cayley graphs, sharp distinctions emerge between non-abelian and abelian underlying groups. Ahmadi et al.\ \cite{ahmadi2003} conjectured that Cayley graphs of symmetric groups do not admit uniform mixing. Gerhardt and Watrous \cite{gerhardt2003} established non-uniform limiting behavior on symmetric groups for natural generating sets, and Sin and Sorci \cite{sinsorci2022} proved that no normal Cayley graph of an extraspecial $p$-group admits instantaneous uniform mixing (whereas oriented normal Cayley graphs on non-abelian Suzuki $2$-groups admitting uniform mixing were recently constructed by Sin \cite{sin2025}). For elementary abelian groups, Mullin \cite{mullin2013}, Zhan \cite{zhan2014}, and Godsil and Zhan \cite{gz2017} constructed abundant families of uniformly mixing Cayley graphs as quotients of Hamming graphs $H(d, q)$ for $q \in \{2, 3, 4\}$. In particular, Godsil and Zhan \cite{gz2017} completely characterized $2(d+2)$-regular Cayley graphs over $\mathbb{Z}_3^d$ mixing at $2\pi/9$ and constructed Cayley graphs over $\mathbb{Z}_q^d$ ($q \in \{3, 4\}$) mixing at time $2\pi/q^k$ for every $k \ge 3$. Cao \cite{cao2025} (building on earlier work with Wan and Feng) studied abelian Cayley graphs via bent functions and autocorrelation polynomials, proving that no abelian Cayley graph mixes uniformly at a nonzero algebraic time, showing that linear Cayley graphs over $\mathbb{Z}_q^r$ require $q \in \{2, 3, 4\}$, constructing cubelike examples over $\mathbb{F}_2^{2k}$ from Boolean bent functions, and ruling out uniform mixing on broad classes of integral abelian Cayley graphs. Whether a non-integral abelian Cayley graph can admit instantaneous uniform mixing has remained a central open question; see \cite{cao2025,coutinho2024}.

The case of \emph{circulant graphs}, namely Cayley graphs of the cyclic group $\mathbb{Z}_n = \mathbb{Z}/n\mathbb{Z}$, has attracted sustained attention for over two decades. Given $n \ge 2$ and a symmetric subset $S = -S \subseteq \mathbb{Z}_n \setminus \{0\}$, the circulant graph $X = \Cay(\mathbb{Z}_n, S)$ has vertex set $\mathbb{Z}_n$, with $u$ and $v$ adjacent whenever $v - u \in S$. By the classical theorem of Bridges and Mena \cite{bridges1982} and So \cite{so2006}, $X$ is integral if and only if $S$ is invariant under multiplication by the unit group $\mathbb{Z}_n^\times$. Although infinitely many integral circulant graphs admit perfect state transfer, as characterized by Ba\v{s}i\'c \cite{basic2013}, Cao \cite{cao2025} showed that the only integral circulant graphs on $n \ge 2$ vertices admitting instantaneous uniform mixing are $K_2$, $K_3$, $C_4$, and $K_4$.

Removing the integrality hypothesis proved substantially harder, even for cycles $C_n = \Cay(\mathbb{Z}_n, \{\pm 1\})$. In 2003, Ahmadi, Belk, Tamon, and Wendler \cite{ahmadi2003} conjectured that $C_3$ and $C_4$ are the only cycles admitting instantaneous uniform mixing. Partial non-existence results were obtained over a series of works. Adamczak et al.\ \cite{adamczak2007} ruled out $C_n$ when $n = 2^u$ ($u \ge 3$) or $n = 2^u p$ ($u \ge 1$ and $p \equiv 3 \pmod 4$ prime). Using the Gelfond--Schneider theorem, Mullin \cite{mullin2013} proved that algebraic transition amplitudes force rational eigenvalue ratios, and together with Godsil and Roy \cite{gmr2017} ruled out all even cycles $C_{2m}$ ($m \ge 3$) as well as all prime cycles $C_p$ ($p \ge 5$) via Haagerup's finiteness theorem for cyclic $p$-roots \cite{haagerup2008}, while showing that $C_p$ admits $\varepsilon$-uniform mixing for every prime $p$. Cao \cite{cao2025} extended the prime-order exclusion to arbitrary circulants $\Cay(\mathbb{Z}_p, S)$ ($p \ge 5$ prime) and introduced a reduction method excluding several composite circulant orders under multiset or rational-angle hypotheses. Cao and Zhu \cite{caozhu2026} ruled out $C_9$ and $C_{15}$ via Dickson polynomials and polynomial ideals, while proving $\varepsilon$-uniform mixing on $C_{p^2}$ for every prime $p$. Very recently, Balani \cite{balani2026} proved unconditionally that no even cycle $C_n$ ($n \ge 6$) admits uniform or $\varepsilon$-uniform mixing, and proved that under Schanuel's conjecture \cite{lang1966}, no cycle $C_n$ ($n \ge 5$) admits instantaneous uniform mixing. Following the formal Lean proof and independent verification of Schanuel's theorem for complex exponentials \cite{openai2026,sutherland2026}, Schanuel's transcendence degree inequality holds unconditionally.

In this paper, we resolve the instantaneous uniform mixing problem for all simple undirected circulant graphs. We prove that every circulant graph admitting instantaneous uniform mixing is necessarily integral, give the complete classification up to isomorphism, and determine all mixing times. Our main results are stated below.

\begin{theorem}\label{thm:main}
Let $n \ge 2$, let $S = -S \subseteq \mathbb{Z}_n \setminus \{0\}$, and let $X = \Cay(\mathbb{Z}_n, S)$. If $X$ admits instantaneous uniform mixing, then $X$ is integral, that is, every eigenvalue of its adjacency matrix is an integer.

Moreover, $X$ admits instantaneous uniform mixing if and only if it is isomorphic to one of the four graphs
\[
K_2, \qquad K_3, \qquad C_4, \qquad K_4,
\]
and all positive mixing times $t > 0$ of these graphs are those listed in Table~\ref{tab:mixing-times}.
\end{theorem}

\begin{table}[!htbp]
\centering
\caption{Simple undirected circulant graphs admitting instantaneous uniform mixing and all their mixing times. Here $k \in \mathbb{Z}$, and only positive values of $t$ are retained.}
\label{tab:mixing-times}
\begin{tabular}{cccc}
\toprule
Order $n$ & Graph $X$ & Connection set $S \subseteq \mathbb{Z}_n$ & Mixing times $t > 0$ \\
\midrule
$2$ & $K_2$ & $\{1\}$ & $\pi/4 + k\pi/2$ \\
$3$ & $K_3$ & $\{\pm 1\}$ & $2k\pi/3 \pm 2\pi/9$ \\
$4$ & $C_4$ & $\{\pm 1\}$ & $\pi/4 + k\pi/2$ \\
$4$ & $K_4$ & $\{1, 2, 3\}$ & $\pi/4 + k\pi/2$ \\
\bottomrule
\end{tabular}
\end{table}

Applying Theorem~\ref{thm:main} to connected $2$-regular circulants immediately settles the cycle conjecture of Ahmadi, Belk, Tamon, and Wendler \cite{ahmadi2003}.

\begin{corollary}\label{cor:cycles}\cite{balani2026}
For $n \ge 3$, the cycle $C_n$ admits instantaneous uniform mixing if and only if $n \in \{3, 4\}$.
\end{corollary}

To establish the integrality statement in Theorem~\ref{thm:main}, we adapt the common-factor approach from Balani's treatment of cycles \cite[Section~4]{balani2026} via Schanuel's theorem \cite{openai2026,sutherland2026}, and then rule out a non-integral eigenvalue by isolating the cyclotomic Galois action at a single prime-power divisor $q = p^a \parallel n$. Once integrality is proved, the classification of the remaining integral circulants follows the divisor and character-sum method of Cao \cite{cao2025}.

Section~\ref{sec:prelim} collects the background on circulant spectra, ring-theoretic autocorrelations, cyclotomic Galois actions, and algebraic independence of complex exponentials used in the proof. We prove Theorem~\ref{thm:main} in Section~\ref{sec:proof}.

\section{Preliminaries}\label{sec:prelim}

Throughout this paper, let $n \ge 2$ be an integer, let $\mathbb{Z}_n = \mathbb{Z}/n\mathbb{Z}$ be the additive group of integers modulo $n$, and let $\mathbb{Z}_n^\times$ be the multiplicative group of units of the ring $\mathbb{Z}/n\mathbb{Z}$. For a prime $p$ and a positive integer $a$, we write $q = p^a \parallel n$ when $p^a \mid n$ and $p^{a+1} \nmid n$. Let $\zeta_n = \mathrm{e}^{2\pi\mathrm{i}/n}$ be the standard primitive $n$-th root of unity in $\mathbb{C}$. For a symmetric connection set $S = -S \subseteq \mathbb{Z}_n \setminus \{0\}$, let $d = |S|$ and let $X = \Cay(\mathbb{Z}_n, S)$ have adjacency matrix $A$ and transition matrix $U(t) = \exp(\mathrm{i}tA)$.

\subsection{Circulant spectra and autocorrelations}

Diagonalizing $A$ by the additive characters of $\mathbb{Z}_n$ gives the eigenvalues
\begin{equation}\label{eq:eigs}
\lambda_j = \sum_{s \in S} \zeta_n^{js} \qquad (j \in \mathbb{Z}_n).
\end{equation}
Because $S = -S$, we have $\lambda_{-j} = \overline{\lambda_j} = \lambda_j \in \mathbb{R}$ for every $j \in \mathbb{Z}_n$. Consequently, either sign convention in the discrete Fourier transform produces the same transition entries. Put $a_j = \mathrm{e}^{\mathrm{i}t\lambda_j}$ for $j \in \mathbb{Z}_n$. Since $U(t)$ is a circulant matrix, every row is a translate of its initial row, and $U(t)_{u,v} = U(t)_{0, v-u}$ where
\begin{equation}\label{eq:U0x}
U(t)_{0,x} = \frac{1}{n} \sum_{j \in \mathbb{Z}_n} a_j \zeta_n^{jx} \qquad (x \in \mathbb{Z}_n).
\end{equation}

\begin{lemma}\label{lem:connected}
Suppose that $X = \Cay(\mathbb{Z}_n, S)$ admits instantaneous uniform mixing at time $t > 0$. Then $X$ is connected, $S$ generates $\mathbb{Z}_n$, and $\lambda_0 = d > 0$ is the unique maximum eigenvalue of $X$, that is, $\lambda_j < d$ for all $0 \neq j \in \mathbb{Z}_n$.
\end{lemma}

\begin{proof}
Transition amplitudes of $U(t) = \exp(\mathrm{i}tA)$ between distinct connected components of $X$ vanish identically. Since $|U(t)_{u,v}|^2 = 1/n > 0$ for all $u, v \in \mathbb{Z}_n$, the graph $X$ is connected, so $S$ generates $\mathbb{Z}_n$. As $n \ge 2$, the generating set $S$ is nonempty and $\lambda_0 = d = |S| > 0$. By \eqref{eq:eigs}, $|\lambda_j| \le d$ for every $j \in \mathbb{Z}_n$. If $\lambda_j = d$, then equality in the triangle inequality forces $\zeta_n^{js} = 1$ for every $s \in S$. Since $S$ generates $\mathbb{Z}_n$, it follows that $\zeta_n^{jx} = 1$ for all $x \in \mathbb{Z}_n$, and therefore $j = 0$.
\end{proof}

We formulate the autocorrelation identity over an arbitrary commutative ring so that it remains valid under polynomial lifts and modular specializations in Section~\ref{sec:proof}.

\begin{definition}\label{def:autocorr}
Let $\Gamma$ be an additive finite abelian group of order $n$, and let $f = (f_j)_{j \in \Gamma}$ be a family of units in a commutative ring $\mathcal{R}$ with identity. For $h \in \Gamma$, the \emph{autocorrelation sum} of $f$ at shift $h$ is defined by
\[
R_h(f) = \sum_{j \in \Gamma} f_{j+h} f_j^{-1}.
\]
\end{definition}

\begin{lemma}\label{lem:autocorr}
Let $\Gamma$ be an additive finite abelian group of order $n$.
\begin{enumerate}
\item Let $f = (f_j)_{j \in \Gamma}$ be a family of units in a commutative ring $\mathcal{R}$. For every group homomorphism $\chi \colon \Gamma \to \mathcal{R}^\times$, we have
\begin{equation}\label{eq:ring-fourier}
\left(\sum_{j \in \Gamma} f_j \chi(j)\right)\left(\sum_{j \in \Gamma} f_j^{-1} \chi(-j)\right) = \sum_{h \in \Gamma} R_h(f)\chi(h).
\end{equation}
In particular, if $R_h(f) = 0$ for every $0 \neq h \in \Gamma$, then the product on the left-hand side of \eqref{eq:ring-fourier} equals $R_0(f) = n$.
\item With $a_j = \mathrm{e}^{\mathrm{i}t\lambda_j}$ for $j \in \mathbb{Z}_n$, the circulant graph $X = \Cay(\mathbb{Z}_n, S)$ admits instantaneous uniform mixing at time $t > 0$ if and only if
\begin{equation}\label{eq:mixing-crit}
R_h(a) = \sum_{j \in \mathbb{Z}_n} \mathrm{e}^{\mathrm{i}t(\lambda_{j+h}-\lambda_j)} = 0 \qquad (0 \neq h \in \mathbb{Z}_n).
\end{equation}
\item For $h \in \mathbb{Z}_n$, put $C_h = |\{j \in \mathbb{Z}_n : \lambda_{j+h} = \lambda_j\}|$. If $X$ admits instantaneous uniform mixing at time $t > 0$, then
\begin{equation}\label{eq:Ch-bound}
C_h \le \frac{n}{2} \qquad (0 \neq h \in \mathbb{Z}_n),
\end{equation}
with equality if and only if $\mathrm{e}^{\mathrm{i}t(\lambda_{j+h}-\lambda_j)} = -1$ for every $j \in \mathbb{Z}_n$ with $\lambda_{j+h} \neq \lambda_j$.
\end{enumerate}
\end{lemma}

\begin{proof}
For (1), expanding the left-hand side of \eqref{eq:ring-fourier} and substituting $k = j + h$ gives
\[
\sum_{k \in \Gamma}\sum_{j \in \Gamma} f_k f_j^{-1} \chi(k - j) = \sum_{h \in \Gamma}\left(\sum_{j \in \Gamma} f_{j+h} f_j^{-1}\right)\chi(h) = \sum_{h \in \Gamma} R_h(f)\chi(h).
\]
Notice that $R_0(f) = \sum_{j \in \Gamma} f_j f_j^{-1} = n$, so vanishing of $R_h(f)$ for all $h \neq 0$ reduces the right-hand side to $n$.

For (2), take $\Gamma = \mathbb{Z}_n$, $\mathcal{R} = \mathbb{C}$, $f = a$, and $\chi(j) = \zeta_n^{jx}$ for $x \in \mathbb{Z}_n$. Since $a_j^{-1} = \overline{a_j}$, equations \eqref{eq:U0x} and \eqref{eq:ring-fourier} give
\[
n^2 |U(t)_{0,x}|^2 = \sum_{h \in \mathbb{Z}_n} R_h(a)\zeta_n^{hx} \qquad (x \in \mathbb{Z}_n).
\]
Because all rows of $U(t)$ are translates of the initial row, uniform mixing at time $t$ holds if and only if $n^2 |U(t)_{0,x}|^2 = n$ for all $x \in \mathbb{Z}_n$. By Fourier inversion on $\mathbb{Z}_n$ and $R_0(a) = n$, this holds if and only if $R_h(a) = 0$ for all $0 \neq h \in \mathbb{Z}_n$.

For (3), take the real part of \eqref{eq:mixing-crit} for $h \neq 0$. Exactly $C_h$ summands satisfy $\lambda_{j+h} = \lambda_j$ and equal $1$, while each of the remaining $n - C_h$ summands has modulus $1$ and hence real part at least $-1$. Thus
\[
0 = \RePart R_h(a) \ge C_h - (n - C_h) = 2C_h - n,
\]
which gives $C_h \le n/2$. Equality holds if and only if each remaining unit-modulus summand has real part $-1$, hence equals $-1$.
\end{proof}

\subsection{Cyclotomic Galois action and integral circulants}

Identify the Galois group $G = \Gal(\mathbb{Q}(\zeta_n)/\mathbb{Q})$ with $\mathbb{Z}_n^\times$, where $w \in \mathbb{Z}_n^\times$ corresponds to the automorphism $\sigma_w$ defined by $\sigma_w(\zeta_n) = \zeta_n^w$. Let
\[
V = \Span_{\mathbb{Q}}\{\lambda_j : j \in \mathbb{Z}_n\} \subseteq \mathbb{Q}(\zeta_n).
\]

\begin{lemma}\label{lem:galois-basic}
Let $X = \Cay(\mathbb{Z}_n, S)$ with eigenvalues $\lambda_j$ given by \eqref{eq:eigs}.
\begin{enumerate}
\item For every $w \in \mathbb{Z}_n^\times$ and every $j \in \mathbb{Z}_n$, we have $\sigma_w(\lambda_j) = \lambda_{wj}$. In particular, $V$ is a rational $G$-module.
\item The following statements are equivalent:
  \begin{enumerate}
  \item $\lambda_{wj} = \lambda_j$ for all $w \in \mathbb{Z}_n^\times$ and $j \in \mathbb{Z}_n$;
  \item every eigenvalue $\lambda_j$ is an integer;
  \item $wS = S$ for every $w \in \mathbb{Z}_n^\times$.
  \end{enumerate}
\item Suppose that $S$ generates $\mathbb{Z}_n$. Let $B = \frac{1}{|G|} \sum_{\sigma \in G} \sigma$ be the averaging projection on $V$. Then $B(V) = \mathbb{Q}\cdot 1$, and $B\lambda_0 = d > B\lambda_j$ for every $0 \neq j \in \mathbb{Z}_n$.
\end{enumerate}
\end{lemma}

\begin{proof}
Part (1) follows directly from applying $\sigma_w$ to \eqref{eq:eigs}.

For (2), if $\lambda_{wj} = \lambda_j$ for all $w \in \mathbb{Z}_n^\times$, then $\sigma_w(\lambda_j) = \lambda_j$ for all $\sigma_w \in G$, so $\lambda_j$ belongs to the fixed field $\mathbb{Q}(\zeta_n)^G = \mathbb{Q}$. Since $\lambda_j$ is a root of the monic integer polynomial $\det(xI - A)$, it is an integer. Conversely, if every $\lambda_j \in \mathbb{Z}$, then every $\sigma_w \in G$ fixes $\lambda_j$, giving $\lambda_{wj} = \lambda_j$. By Fourier inversion of \eqref{eq:eigs}, the indicator function $\mathbf{1}_S$ of $S$ on $\mathbb{Z}_n$ satisfies
\[
\mathbf{1}_S(x) = \frac{1}{n}\sum_{j \in \mathbb{Z}_n} \lambda_j \zeta_n^{-jx} \qquad (x \in \mathbb{Z}_n).
\]
Replacing $x$ by $w^{-1}x$ and changing variables $j' = w^{-1}j$ shows that $\lambda_{wj'} = \lambda_{j'}$ for all $j'$ if and only if $\mathbf{1}_S(w^{-1}x) = \mathbf{1}_S(x)$ for all $x$, that is, $wS = S$ (compare \cite{bridges1982,so2006}).

For (3), since $S$ generates $\mathbb{Z}_n$ and $n \ge 2$, we have $\lambda_0 = d > 0$, so $1 = d^{-1}\lambda_0 \in V$. Every element of $B(V)$ lies in $\mathbb{Q}(\zeta_n)^G = \mathbb{Q}$, hence $B(V) = \mathbb{Q}\cdot 1$ and $B\lambda_0 = d$. For $0 \neq j \in \mathbb{Z}_n$ and $w \in \mathbb{Z}_n^\times$, we have $wj \neq 0$ in $\mathbb{Z}_n$, so the triangle-inequality argument in the proof of Lemma~\ref{lem:connected} gives $\lambda_{wj} < d$. Averaging over $w \in \mathbb{Z}_n^\times$ yields $B\lambda_j < d = B\lambda_0$.
\end{proof}

\subsection{Algebraic independence of complex exponentials}

Our transcendence argument relies on Schanuel's theorem for complex exponentials \cite{lang1966,openai2026,sutherland2026}. It states that for any complex numbers $z_1, \dots, z_r$ that are linearly independent over $\mathbb{Q}$, the transcendence degree over $\mathbb{Q}$ of the field generated by $z_1, \dots, z_r$ and $\mathrm{e}^{z_1}, \dots, \mathrm{e}^{z_r}$ is at least $r$. We deduce the following algebraic independence criterion.

\begin{lemma}\label{lem:transcendence}
Let $1, \alpha_2, \dots, \alpha_r$ be algebraic numbers that are linearly independent over $\mathbb{Q}$, and let $s \in \mathbb{C} \setminus \{0\}$. If $\mathrm{e}^s$ is algebraic over the field $F = \mathbb{Q}(\mathrm{e}^{s\alpha_2}, \dots, \mathrm{e}^{s\alpha_r})$, then $\mathrm{e}^{s\alpha_2}, \dots, \mathrm{e}^{s\alpha_r}$ are algebraically independent over $\mathbb{Q}$.
\end{lemma}

\begin{proof}
Put $z_1 = s$ and $z_i = s\alpha_i$ for $2 \le i \le r$. Since $s \neq 0$ and $1, \alpha_2, \dots, \alpha_r$ are linearly independent over $\mathbb{Q}$, the complex numbers $z_1, \dots, z_r$ are linearly independent over $\mathbb{Q}$. Schanuel's theorem for complex exponentials \cite{openai2026,sutherland2026} gives
\[
r \le \trdeg_{\mathbb{Q}} \mathbb{Q}(z_1, \dots, z_r, \mathrm{e}^{z_1}, \dots, \mathrm{e}^{z_r}).
\]
Because each $\alpha_i$ is algebraic over $\mathbb{Q}$ and $\mathrm{e}^{z_1} = \mathrm{e}^s$ is algebraic over $F$, every generator of $\mathbb{Q}(z_1, \dots, z_r, \mathrm{e}^{z_1}, \dots, \mathrm{e}^{z_r})$ is algebraic over $F(s)$. Consequently,
\[
r \le \trdeg_{\mathbb{Q}} F(s) \le 1 + \trdeg_{\mathbb{Q}} F.
\]
Hence $\trdeg_{\mathbb{Q}} F \ge r - 1$. Since $F$ is generated over $\mathbb{Q}$ by the $r - 1$ numbers $\mathrm{e}^{s\alpha_2}, \dots, \mathrm{e}^{s\alpha_r}$, these generators are algebraically independent over $\mathbb{Q}$.
\end{proof}

\section{Proof of Theorem~\ref{thm:main}}\label{sec:proof}

We first prove in Subsections~\ref{subsec:local}--\ref{subsec:prime-two} that no cyclotomic automorphism can move an eigenvalue of a circulant graph admitting instantaneous uniform mixing. We then complete the proof of Theorem~\ref{thm:main} in Subsection~\ref{subsec:main-proof}.

\subsection{A local spectral component and a common polynomial factor}\label{subsec:local}

Throughout Subsections~\ref{subsec:local}--\ref{subsec:prime-two}, assume by contradiction that $X = \Cay(\mathbb{Z}_n, S)$ admits instantaneous uniform mixing at time $t > 0$ and that some automorphism $\sigma_w \in G$ moves an eigenvalue. By Lemma~\ref{lem:connected}, $S$ generates $\mathbb{Z}_n$ and $\lambda_0 = d > 0$. Let $r = \dim_{\mathbb{Q}} V$. Since $1 \in V$ and $G$ does not act trivially on $V$, we have $r \ge 2$.

For an exact prime-power divisor $q = p^a \parallel n$, write $m = n/q$. Since $\gcd(q, m) = 1$, we identify the index group $\mathbb{Z}_n$ with $\Gamma = \mathbb{Z}_q \times \mathbb{Z}_m$ and write elements of $\Gamma$ as $j = (u, v)$ with $u \in \mathbb{Z}_q$ and $v \in \mathbb{Z}_m$. Under the decomposition $G \cong \mathbb{Z}_q^\times \times \mathbb{Z}_m^\times$, the local factor $\mathcal{U} = \mathbb{Z}_q^\times$ acts on the first coordinate $u$ alone while fixing $v$. Define the subgroup $H \le \mathcal{U}$ by
\[
H = \begin{cases}
\mathcal{U}, & \text{if } a = 1,\\
\ker(\mathbb{Z}_q^\times \longrightarrow \mathbb{Z}_{q/p}^\times), & \text{if } a \ge 2.
\end{cases}
\]
When $a \ge 2$, the elements of $H$ are precisely $1 + \ell q/p \pmod q$ for $0 \le \ell < p$, so $|H| = p$.

\begin{lemma}\label{lem:choose-q}
There exists an exact prime-power divisor $q = p^a \parallel n$ for which $H$ acts nontrivially on $V$.
\end{lemma}

\begin{proof}
Since $G = \prod_{q \parallel n} \mathbb{Z}_q^\times$ acts nontrivially on $V$, at least one local factor $\mathcal{U} = \mathbb{Z}_q^\times$ acts nontrivially on $V$. Fix such a prime power $q = p^a \parallel n$. If $a = 1$, then $H = \mathcal{U}$ by definition. If $q = 4$, then $\mathbb{Z}_2^\times$ is trivial, and therefore $H = \mathcal{U}$ as well.

In all remaining cases, either $p$ is odd and $a \ge 2$, or $p = 2$ and $q = 2^a \ge 8$. Suppose by contradiction that $H$ fixes $V$ pointwise. Take the nonzero shift $h = (q/p, 0) \in \mathbb{Z}_q \times \mathbb{Z}_m$. For every unit $u \in \mathbb{Z}_q^\times$, choose $0 \le \ell < p$ with $\ell u \equiv 1 \pmod p$. Then $\ell u q/p \equiv q/p \pmod q$, so
\[
u + \frac{q}{p} = \left(1 + \frac{\ell q}{p}\right)u \quad \text{in } \mathbb{Z}_q.
\]
Because $1 + \ell q/p \in H$ fixes $V$, we obtain $\lambda_{u + q/p, v} = \lambda_{u, v}$ for every $u \in \mathbb{Z}_q^\times$ and $v \in \mathbb{Z}_m$. Thus $C_h \ge |\mathbb{Z}_q^\times| m = n - n/p$. When $p \ge 3$, this gives $C_h \ge 2n/3 > n/2$, contradicting \eqref{eq:Ch-bound}. When $p = 2$ and $q \ge 8$, the even coordinate $u = q/4$ satisfies $u + q/2 = 3q/4 = -u$ in $\mathbb{Z}_q$; since $\lambda_{-j} = \lambda_j$, the index $j_0 = (q/4, 0)$ satisfies $\lambda_{j_0 + h} = \lambda_{-j_0} = \lambda_{j_0}$, contributing at least one additional equality beyond the $n/2$ odd first coordinates. Hence $C_h \ge n/2 + 1 > n/2$, again contradicting \eqref{eq:Ch-bound}.
\end{proof}

Fix $q = p^a \parallel n$ satisfying Lemma~\ref{lem:choose-q}. Define the projection
\[
E = I - \frac{1}{|H|}\sum_{\sigma \in H}\sigma, \qquad W = EV.
\]
Since $G$ is abelian, $E$ commutes with $G$ and $W$ is a nonzero $G$-submodule of $V$ with $W^H = 0$, where $W^H = \{w \in W : \sigma w = w \text{ for all } \sigma \in H\}$. Moreover, $BE = EB = 0$ because $\sigma B = B$ for every $\sigma \in G$. Together with Lemma~\ref{lem:galois-basic}(3), this yields the $G$-invariant direct sum decomposition
\begin{equation}\label{eq:V-decomp}
V = \mathbb{Q}\cdot 1 \oplus W \oplus (\ker B \cap \ker E).
\end{equation}
Let $\ell = \dim_{\mathbb{Q}} W \ge 1$. Consider the additive subgroup $\Lambda \subset W$ generated over $\mathbb{Z}$ by all elements $E\lambda_j$ ($j \in \Gamma$). As a finitely generated torsion-free abelian group spanning $W$ over $\mathbb{Q}$, the lattice $\Lambda$ admits a $\mathbb{Z}$-basis of size $\ell$. Since $\Lambda$ is $G$-stable, this $\mathbb{Z}$-basis forms a $\mathbb{Q}$-basis of $W$ under which every $\sigma \in G$ acts by an invertible integer matrix of size $\ell \times \ell$. Extend it by $1 \in \mathbb{Q}\cdot 1$ and a $\mathbb{Q}$-basis of $\ker B \cap \ker E$ to obtain a basis $1, \alpha_2, \dots, \alpha_r$ of $V$ adapted to \eqref{eq:V-decomp}, where $\alpha_2, \dots, \alpha_{\ell+1}$ is our integral $G$-basis of $W$.

Choose a positive integer $L$ clearing all denominators in the expansions of $\lambda_j$ ($j \in \Gamma$) in the basis $1, \alpha_2, \dots, \alpha_r$, so that
\[
L\lambda_j = b_j + \sum_{i=2}^r v_{ji}\alpha_i, \qquad b_j = LB\lambda_j \in \mathbb{Z}, \qquad v_{ji} \in \mathbb{Z}.
\]
Let $\mathcal{L} = \mathbb{Z}[Z_2^{\pm 1}, \dots, Z_r^{\pm 1}]$ be the Laurent polynomial ring in $Z = (Z_2, \dots, Z_r)$. Writing $v_j = (v_{j2}, \dots, v_{jr})$ and $Z^{\nu} = \prod_{i=2}^r Z_i^{\nu_i}$, define
\[
M_j(x, Z) = x^{b_j} Z^{v_j} \in \mathcal{L}[x^{\pm 1}], \qquad F_h(x, Z) = R_h(M) = \sum_{j \in \Gamma} M_{j+h}(x, Z) M_j(x, Z)^{-1} \in \mathcal{L}[x^{\pm 1}].
\]
Each $F_h$ is a sum of Laurent monomials with positive integer coefficients on its support. Evaluating at $x_* = \mathrm{e}^{\mathrm{i}t/L}$ and $Z_{i,*} = \mathrm{e}^{\mathrm{i}t\alpha_i/L}$ ($2 \le i \le r$) gives $M_j(x_*, Z_*) = \mathrm{e}^{\mathrm{i}t\lambda_j} = a_j$. By \eqref{eq:mixing-crit}, $(x_*, Z_*)$ is a common zero of $F_h(x, Z)$ for all $0 \neq h \in \Gamma$.

\begin{lemma}\label{lem:common-factor}
There exists a monic polynomial $P_0 \in \mathcal{L}[x]$ of positive $x$-degree with constant term $P_0(0, Z) \in \mathcal{L}^\times$ such that $P_0$ divides $F_h$ in $\mathcal{L}[x^{\pm 1}]$ for every $0 \neq h \in \Gamma$.
\end{lemma}

\begin{proof}
Choose $h \in \Gamma$ minimizing $b_h$. By Lemma~\ref{lem:galois-basic}(3), $b_0 = Ld$ is the strict maximum among all $b_j$ ($j \in \Gamma$). Hence $h \neq 0$, and $\lambda_{-j} = \lambda_j$ implies $b_{-h} = b_h < b_0$. For any $j \in \Gamma$, the exponent of $x$ in $M_{j+h}M_j^{-1}$ satisfies
\[
-(b_0 - b_h) \le b_{j+h} - b_j \le b_0 - b_h.
\]
Since $b_{j+h} \le b_0$ with equality only at $j = -h$ and $b_j \ge b_h$ for all $j \in \Gamma$ with $b_{-h} = b_h$, the upper bound $b_0 - b_h$ is attained uniquely at $j = -h$. Similarly, since $b_j \le b_0$ with equality only at $j = 0$, the lower bound $-(b_0 - b_h)$ is attained uniquely at $j = 0$. The coefficients of $x^{b_0 - b_h}$ and $x^{-(b_0 - b_h)}$ in $F_h(x, Z)$ are therefore single Laurent monomials $Z^{v_0 - v_{-h}}$ and $Z^{v_h - v_0}$, both of which are units in $\mathcal{L}$. Multiplying $F_h(x, Z)$ by $Z^{v_{-h} - v_0} x^{b_0 - b_h} \in (\mathcal{L}[x^{\pm 1}])^\times$ produces a monic polynomial $D_0 \in \mathcal{L}[x]$ of degree $2(b_0 - b_h) > 0$ whose constant term $D_0(0, Z) = Z^{v_h + v_{-h} - 2v_0}$ belongs to $\mathcal{L}^\times$.

Since $D_0(x_*, Z_*) = 0$ and $D_0$ is monic in $x$, the number $x_* = \mathrm{e}^{\mathrm{i}t/L}$ is algebraic over $\mathbb{Q}(Z_*)$. Because $1, \alpha_2, \dots, \alpha_r \in \mathbb{Q}(\zeta_n)$ are algebraic numbers linearly independent over $\mathbb{Q}$ and $s = \mathrm{i}t/L \neq 0$, Lemma~\ref{lem:transcendence} shows that the $r - 1$ coordinates $Z_{2,*}, \dots, Z_{r,*}$ are algebraically independent over $\mathbb{Q}$. Evaluation $Z \mapsto Z_*$ therefore induces a field isomorphism $\mathbb{Q}(Z) \xrightarrow{\sim} \mathbb{Q}(Z_*)$.

Let $P_0 \in \mathbb{Q}(Z)[x]$ be the monic minimal polynomial of $x_*$ over $\mathbb{Q}(Z)$ under this isomorphism. Since $D_0(x_*, Z_*) = 0$, we have $P_0 \mid D_0$ in $\mathbb{Q}(Z)[x]$ and $\deg_x P_0 \ge 1$. Because $\mathcal{L}$ is a unique factorization domain with fraction field $\mathbb{Q}(Z)$ and $D_0 \in \mathcal{L}[x]$ is monic, Gauss's lemma implies that both $P_0$ and $D_0 / P_0$ lie in $\mathcal{L}[x]$. Evaluating $D_0(x, Z) = P_0(x, Z)(D_0/P_0)(x, Z)$ at $x = 0$ shows that $P_0(0, Z)$ divides the unit $D_0(0, Z)$ in $\mathcal{L}$, so $P_0(0, Z) \in \mathcal{L}^\times$.

Finally, for any $0 \neq h' \in \Gamma$, choose an integer $N \ge 0$ such that $x^N F_{h'}(x, Z) \in \mathcal{L}[x]$. Since $F_{h'}(x_*, Z_*) = 0$, the minimal polynomial $P_0$ divides $x^N F_{h'}$ in $\mathbb{Q}(Z)[x]$. Because $P_0$ is monic with coefficients in $\mathcal{L}$, polynomial division with remainder of $x^N F_{h'}$ by $P_0$ takes place inside $\mathcal{L}[x]$ and yields zero remainder, since the remainder vanishes in $\mathbb{Q}(Z)[x]$. Thus $P_0$ divides $F_{h'}$ in $\mathcal{L}[x^{\pm 1}]$.
\end{proof}

We now specialize away the third summand of \eqref{eq:V-decomp}. Retain $x$ and relabel the variables $(Z_2, \dots, Z_{\ell+1})$ corresponding to $W$ as $Y = (Y_1, \dots, Y_\ell)$, while setting $Z_i = 1$ for $\ell + 2 \le i \le r$. Denote the image of $P_0$ under this specialization by $P \in \mathbb{Z}[Y^{\pm 1}][x]$ and the image of $M_{u,v}$ by $f_{u,v}(x, Y)$ for $(u, v) \in \Gamma = \mathbb{Z}_q \times \mathbb{Z}_m$. Then
\begin{equation}\label{eq:specialized}
f_{u,v}(x, Y) = x^{b_{u,v}} Y^{\beta_{u,v}}, \qquad P \mid R_h(f) \quad (0 \neq h \in \Gamma) \quad \text{in } \mathbb{Z}[Y^{\pm 1}][x^{\pm 1}],
\end{equation}
where $\beta_{u,v} = (v_{(u,v),2}, \dots, v_{(u,v),\ell+1}) \in \mathbb{Z}^\ell$ is the coordinate vector of $LE\lambda_{u,v}$ in our integral $G$-basis of $W$. Because specialization maps units of $\mathcal{L}$ to units of $\mathbb{Z}[Y^{\pm 1}]$ and preserves monicity in $x$, the polynomial $P$ remains monic in $x$ of positive degree $\deg_x P = \deg_x P_0 \ge 1$ with constant term $P(0, Y) \in (\mathbb{Z}[Y^{\pm 1}])^\times$ (that is, $P(0, Y) = \pm Y^\gamma$ for some $\gamma \in \mathbb{Z}^\ell$). No irreducibility of $P$ after specialization is needed: in any commutative ring into which $\mathbb{Z}[Y^{\pm 1}][x^{\pm 1}]$ maps with $P$ sent to $0$, the relations $R_h(f) = 0$ ($h \neq 0$) hold and \eqref{eq:ring-fourier} has right-hand side $n$.

For fixed $v \in \mathbb{Z}_m$, we call the set $\{(u, v) : u \in \mathbb{Z}_q\}$ the \emph{$v$-th row} of $\Gamma$. Record the structure of the exponents along each row:
\begin{itemize}
\item If $p \mid u$, then $(1 + \ell q/p)u \equiv u \pmod q$ for all $\ell$, so $H$ fixes $(u, v)$ and $E\lambda_{u,v} = 0$, giving $\beta_{u,v} = 0$.
\item If $u \in \mathcal{U} = \mathbb{Z}_q^\times$, then $\lambda_{u,v} = \sigma_u \lambda_{1,v}$, so $b_{u,v} = b_{1,v}$ and $\beta_{u,v} = \sigma_u \beta_{1,v}$ (under the integral matrix action of $\mathcal{U}$ on $\mathbb{Z}^\ell$).
\end{itemize}
The distinct exponent vectors at unit positions $u \in \mathcal{U}$ in row $v$ therefore form the orbit $\Omega_v = \mathcal{U}\beta_{1,v} \subseteq \mathbb{Z}^\ell$, and each vector in $\Omega_v$ occurs exactly $g_v = |\Stab_{\mathcal{U}}(\beta_{1,v})|$ times. Since $W \neq 0$ and the terms with $p \mid u$ have $\beta_{u,v} = 0$, at least one row $v \in \mathbb{Z}_m$ satisfies $\beta_{1,v} \neq 0$. Whenever $\beta_{1,v} \neq 0$, we have $|\Omega_v| \ge 2$, because a singleton orbit would be fixed by $H \le \mathcal{U}$, contradicting $W^H = 0$. Moreover, when $p$ is odd, we have
\begin{equation}\label{eq:p-not-div-gv}
\beta_{1,v} \neq 0 \implies p \nmid g_v.
\end{equation}
Indeed, if $a = 1$, then $g_v \mid |\mathcal{U}| = p - 1$, which is coprime to $p$. If $a \ge 2$ and $p$ is odd, then $\mathcal{U} = \mathbb{Z}_{p^a}^\times$ is cyclic of order $p^{a-1}(p - 1)$ and $H$ is its unique subgroup of order $p$; thus if $p \mid g_v$, the stabilizer $\Stab_{\mathcal{U}}(\beta_{1,v})$ would contain $H$, forcing $\beta_{1,v} \in W^H = 0$, a contradiction.

\subsection{Odd primes: group algebra and rationality of roots}\label{subsec:odd-roots}

Suppose in Subsections~\ref{subsec:odd-roots} and \ref{subsec:odd-repeated} that $p$ is odd. Let $k = \overline{\mathbb{F}}_p$ be an algebraic closure of $\mathbb{F}_p$, and let $\overline{P} \in k[Y^{\pm 1}][x]$ denote the coefficientwise reduction of $P$ modulo $p$. The polynomial $\overline{P}$ remains monic in $x$ of positive degree with unit constant term $\overline{P}(0, Y) \in (k[Y^{\pm 1}])^\times$, while all Laurent exponents in $Y$ remain integer vectors in $\mathbb{Z}^\ell$.

\begin{lemma}\label{lem:orbit-indep}
Let $v \in \mathbb{Z}_m$ satisfy $\beta_{1,v} \neq 0$, and put $\Omega = \Omega_v$. Define the orbit sums
\[
J = \sum_{\gamma \in \Omega} Y^\gamma, \qquad J^- = \sum_{\gamma \in \Omega} Y^{-\gamma}
\]
in $k[Y^{\pm 1}]$. If $\Omega \neq -\Omega$, then $J$ and $J^-$ are algebraically independent over $k$.
\end{lemma}

\begin{proof}
Average an inner product on $W \otimes_{\mathbb{Q}} \mathbb{R} \cong \mathbb{R}^\ell$ over the finite group $\mathcal{U}$ to obtain a $\mathcal{U}$-invariant inner product. Every vector in $\Omega = \mathcal{U}\beta_{1,v}$ then has the same nonzero Euclidean norm. If two distinct vectors in $\Omega$ were proportional over $\mathbb{R}$, they would have to be negatives of one another; by transitivity of the linear action of $\mathcal{U}$ on $\Omega$, this would imply $\Omega = -\Omega$, contrary to assumption. Thus no two distinct vectors in $\Omega$ are proportional.

Choose a real linear functional $\varphi \colon \mathbb{R}^\ell \to \mathbb{R}$ outside the finitely many proper hyperplanes orthogonal to differences of distinct points of $\Omega$, so that $\varphi$ takes pairwise distinct values on $\Omega$. Let $\gamma_+$ and $\gamma_-$ be the unique elements of $\Omega$ at which $\varphi$ attains its maximum and minimum, respectively. Since $|\Omega| \ge 2$, we have $\gamma_+ \neq \gamma_-$, and since no two distinct vectors of $\Omega$ are proportional, $\gamma_+$ and $\gamma_-$ are linearly independent over $\mathbb{R}$.

Extend $\varphi$ to monomials by declaring the weight of $Y^\gamma$ to be $\varphi(\gamma)$. The maximum $\varphi$-weight occurring in $J$ is $\varphi(\gamma_+) > \varphi(\gamma)$ ($\gamma \in \Omega \setminus \{\gamma_+\}$), and the maximum $\varphi$-weight occurring in $J^-$ is $-\varphi(\gamma_-) > -\varphi(\gamma)$ ($\gamma \in \Omega \setminus \{\gamma_-\}$). Consequently, for every pair of integers $i, j \ge 0$, the product $J^i (J^-)^j$ has a unique monomial of maximum $\varphi$-weight, namely $Y^{i\gamma_+ - j\gamma_-}$, and its coefficient is $1$ (also in characteristic $p$). Because $\gamma_+$ and $\gamma_-$ are linearly independent, distinct pairs $(i, j)$ produce distinct leading exponents $i\gamma_+ - j\gamma_-$. In any nonzero polynomial $\sum c_{i,j} J^i (J^-)^j$ with coefficients in $k$, look at the pairs $(i, j)$ with $c_{i,j} \neq 0$ that maximize $i\varphi(\gamma_+) - j\varphi(\gamma_-)$: their leading monomials $c_{i,j} Y^{i\gamma_+ - j\gamma_-}$ are pairwise distinct and cannot be cancelled by each other or by any term of strictly smaller $\varphi$-weight. Thus $J$ and $J^-$ are algebraically independent over $k$.
\end{proof}

\begin{proposition}\label{prop:Pbar-constant}
Every root of $\overline{P}$ in an algebraic closure of $k(Y)$ belongs to $k^\times$. In particular, $\overline{P} \in k[x]$.
\end{proposition}

\begin{proof}
Let $z$ be a root of $\overline{P}$ in an algebraic closure of $k(Y)$. Since $\overline{P}(0, Y)$ is a unit in $k[Y^{\pm 1}]$, we have $z \neq 0$. Suppose by contradiction that $z \notin k$. Because $k = \overline{\mathbb{F}}_p$ is algebraically closed, $z$ is transcendental over $k$. Put $K = k(Y, z)$ and $d_{u,v} = f_{u,v}(z, Y) = z^{b_{u,v}} Y^{\beta_{u,v}} \in K^\times$ for $(u, v) \in \mathbb{Z}_q \times \mathbb{Z}_m$. Since $p \nmid m$ and $k$ is algebraically closed of characteristic $p$, there exists a primitive $m$-th root of unity $\xi \in k^\times$.

For each $s \in \mathbb{Z}_m$, consider the elements
\[
\Phi_s(T) = \sum_{(u,v) \in \mathbb{Z}_q \times \mathbb{Z}_m} d_{u,v} T^u \xi^{sv}, \qquad \Psi_s(T) = \sum_{(u,v) \in \mathbb{Z}_q \times \mathbb{Z}_m} d_{u,v}^{-1} T^{-u} \xi^{-sv}
\]
in the commutative group algebra
\[
\mathcal{A}_K = K[T]/(T^q - 1) = K[T]/((T - 1)^q),
\]
where $T^q - 1 = (T - 1)^q$ holds in characteristic $p$ because $q = p^a$. In $\mathcal{A}_K$, the class of $T$ has order dividing $q$, so $(u, v) \mapsto T^u \xi^{sv}$ is a group homomorphism from $\mathbb{Z}_q \times \mathbb{Z}_m$ to $\mathcal{A}_K^\times$. Since $\overline{P}(z, Y) = 0$, equation \eqref{eq:specialized} implies $R_h(d) = 0$ in $K$ for every $0 \neq h \in \Gamma$. Applying Lemma~\ref{lem:autocorr}(1) in $\mathcal{A}_K$ gives
\[
\Phi_s(T)\Psi_s(T) = n = p^a m = 0 \quad \text{in } \mathcal{A}_K.
\]

We first verify that $\Phi_s \neq 0$ and $\Psi_s \neq 0$ in $\mathcal{A}_K$. In the $K$-basis $1, T, \dots, T^{q-1}$ of $\mathcal{A}_K$, only $u = 0$ contributes to the coefficient of $T^0$ in $\Phi_s(T)$ and in $\Psi_s(T)$. Since $\beta_{0,v} = 0$ for all $v \in \mathbb{Z}_m$, the coefficients of $T^0$ in $\Phi_s(T)$ and $\Psi_s(T)$ are, respectively,
\[
\sum_{v \in \mathbb{Z}_m} z^{b_{0,v}} \xi^{sv} \qquad \text{and} \qquad \sum_{v \in \mathbb{Z}_m} z^{-b_{0,v}} \xi^{-sv}.
\]
By Lemma~\ref{lem:galois-basic}(3), $b_{0,0} > b_{0,v}$ for every $0 \neq v \in \mathbb{Z}_m$. Thus $v = 0$ contributes the unique highest power of $z$ in the first sum and the unique lowest power of $z$ in the second sum, each with coefficient $1$. Since $z$ is transcendental over $k$, neither sum vanishes in $K$, so $\Phi_s \neq 0$ and $\Psi_s \neq 0$.

Next consider the augmentation homomorphism $\mathcal{A}_K \to K$ sending $T \mapsto 1$. Because $T - 1$ is nilpotent in $\mathcal{A}_K = K[T]/((T - 1)^q)$ and $K$ is a field, an element of $\mathcal{A}_K$ is a unit if and only if its value at $T = 1$ is nonzero. Since $\Phi_s \Psi_s = 0$ with both factors nonzero, neither $\Phi_s$ nor $\Psi_s$ can be a unit in $\mathcal{A}_K$. Therefore $\Phi_s(1) = \Psi_s(1) = 0$ for every $s \in \mathbb{Z}_m$. Because $m$ is invertible in $k$ and $\xi$ has order $m$ (including the trivial case $m = 1$ with $\xi = 1$), Fourier inversion over $\mathbb{Z}_m$ yields
\begin{equation}\label{eq:row-vanish}
\sum_{u \in \mathbb{Z}_q} d_{u,v} = \sum_{u \in \mathbb{Z}_q} d_{u,v}^{-1} = 0 \qquad (v \in \mathbb{Z}_m).
\end{equation}
We distinguish two cases according to the exponent $a$ in $q = p^a$.

\emph{Case 1: $a = 1$.} Choose $v \in \mathbb{Z}_m$ with $\beta_{1,v} \neq 0$, let $\Omega = \Omega_v$, $g = g_v$, and let $J, J^-$ be the orbit sums of Lemma~\ref{lem:orbit-indep}. Here $u = 0$ is the unique nonunit in $\mathbb{Z}_p$, where $d_{0,v} = z^{b_{0,v}}$, while the $p - 1$ units contribute $g z^{b_{1,v}} J$ to the first sum in \eqref{eq:row-vanish} and $g z^{-b_{1,v}} J^-$ to the second. Equation \eqref{eq:row-vanish} thus reads
\[
g J = -z^{b_{0,v} - b_{1,v}}, \qquad g J^- = -z^{b_{1,v} - b_{0,v}}.
\]
Multiplying these two identities gives $g^2 J J^- = 1$ in $K$. Notice that this equation involves only $Y$ and scalars, so it holds in the subring $k[Y^{\pm 1}] \subset K$. Since $p \nmid g$ by \eqref{eq:p-not-div-gv}, $J$ would be a unit in $k[Y^{\pm 1}]$. However, the only units of $k[Y^{\pm 1}]$ are nonzero scalar monomials, whereas $|\Omega| \ge 2$ gives $J$ at least two distinct monomials, a contradiction.

\emph{Case 2: $a \ge 2$.} Consider row $v = 0$. Put $A_0 = b_{0,0}$, $B_0 = b_{q/p, 0}$, and $C_0 = b_{1,0}$; by Lemma~\ref{lem:galois-basic}(3), $A_0 > B_0$. For every nonunit $u \in p\mathbb{Z}_q$, we have $\beta_{u,0} = 0$, so $d_{u,0} = z^{b_{u,0}}$. Moreover, $\mathcal{U} = \mathbb{Z}_q^\times$ acts transitively on the set of elements of $\mathbb{Z}_q$ of any given additive order $p^j$ ($0 \le j < a$), so $b_{u,0}$ is constant on each such set. Order $1$ ($u = 0$) contributes $z^{A_0}$; order $p$ ($u$ a unit multiple of $q/p$) has $p - 1$ elements and contributes $(p - 1)z^{B_0} = -z^{B_0}$ in characteristic $p$; and for $2 \le j < a$, order $p^j$ has $p^{j-1}(p - 1)$ elements, which vanishes in $k$. Consequently, the nonunit sum in \eqref{eq:row-vanish} for $v = 0$ equals $z^{A_0} - z^{B_0}$ (and $z^{-A_0} - z^{-B_0}$ for the inverse sum), which are nonzero because $A_0 > B_0$ and $z$ is transcendental over $k$.

If $\beta_{1,0} = 0$, then every unit $u \in \mathcal{U}$ satisfies $d_{u,0} = z^{C_0}$, so the unit sum in \eqref{eq:row-vanish} is $|\mathcal{U}| z^{C_0} = p^{a-1}(p - 1)z^{C_0} = 0$ in $K$ (as $a \ge 2$), leaving $z^{A_0} - z^{B_0} = 0$, a contradiction. Therefore $\beta_{1,0} \neq 0$. Writing $\Omega = \Omega_0$, $g = g_0$, and $J, J^-$ for the orbit sums of row $0$, equation \eqref{eq:row-vanish} becomes
\begin{equation}\label{eq:case-a-ge-2}
\begin{aligned}
g J &= -z^{-C_0}(z^{A_0} - z^{B_0}),\\
g J^- &= -z^{C_0}(z^{-A_0} - z^{-B_0}).
\end{aligned}
\end{equation}
By \eqref{eq:p-not-div-gv}, $g$ is nonzero in $k$, so both sides of \eqref{eq:case-a-ge-2} are nonzero. If $\Omega = -\Omega$, then $J = J^-$, and dividing the first equation of \eqref{eq:case-a-ge-2} by the second gives
\[
1 = \frac{z^{-C_0}(z^{A_0} - z^{B_0})}{z^{C_0}(z^{-A_0} - z^{-B_0})} = -z^{A_0 + B_0 - 2C_0}.
\]
This is impossible: if $A_0 + B_0 - 2C_0 \neq 0$ it contradicts the transcendence of $z$ over $k$, while if $A_0 + B_0 - 2C_0 = 0$ it yields $1 = -1$ in odd characteristic $p$. If instead $\Omega \neq -\Omega$, then $J$ and $J^-$ are algebraically independent over $k$ by Lemma~\ref{lem:orbit-indep}, whereas \eqref{eq:case-a-ge-2} places both $J$ and $J^-$ in the rational function field $k(z)$, which has transcendence degree $1$ over $k$, again a contradiction.

Thus every root of $\overline{P}$ lies in $k^\times$. Since $\overline{P}$ is monic in $x$, multiplying its linear factors $(x - c)$ ($c \in k^\times$) with their multiplicities shows that $\overline{P} \in k[x]$.
\end{proof}

\subsection{Odd primes: repeated roots and elimination}\label{subsec:odd-repeated}

Continue assuming that $p$ is odd. By Proposition~\ref{prop:Pbar-constant}, $\overline{P} \in k[x]$ with $\overline{P}(0) \in k^\times$. Choose a finite subfield $k_0 \subset k$ containing all roots of $\overline{P}$ together with a primitive $m$-th root of unity $\xi \in k^\times$ (recall $p \nmid m$). Fix any root $c \in k_0^\times$ of $\overline{P}$ and factor $\overline{P}$ in $k_0[x]$ as
\begin{equation}\label{eq:Pbar-factor}
\overline{P}(x) = (x - c)^e \overline{Q}(x), \qquad e \ge 1, \qquad \overline{Q}(c) \neq 0.
\end{equation}
The multiplicity $e$ may be arbitrary, including the case $p \mid e$. Set
\[
\mathcal{B} = \mathbb{Z}[Y^{\pm 1}][x, \eta]/(P(x, Y), \eta^m - 1),
\]
and let $\rho \colon \mathcal{B} \to k_0[Y^{\pm 1}]$ be the ring homomorphism induced by reducing integer coefficients modulo $p$ and sending $x \mapsto c$ and $\eta \mapsto \xi$. Since $P(x, Y)$ and $\eta^m - 1$ are monic with unit constant terms in $\mathbb{Z}[Y^{\pm 1}]$, both $x$ and $\eta$ are units in $\mathcal{B}$.

\begin{lemma}\label{lem:repeated-root}
If $U, V' \in \mathcal{B}$ satisfy $UV' = p^a m$ in $\mathcal{B}$, then $\rho(U)$ is either zero or a unit of $k_0[Y^{\pm 1}]$.
\end{lemma}

\begin{proof}
Let $\mathcal{O}$ be the ring of integers of the unramified extension of $\mathbb{Q}_p$ with residue field $k_0$, so $\mathcal{O}$ is a complete discrete valuation ring with uniformizer $p$ and $\mathcal{O}/p\mathcal{O} \cong k_0$. Because $p \nmid m$, we have $m\xi^{m-1} \neq 0$ in $k_0$, so Hensel's lemma lifts the simple root $\xi$ of $\eta^m - 1$ to a root $\widetilde{\xi} \in \mathcal{O}$ of order $m$. Form the $p$-adic completion
\[
R = \varprojlim_{j \ge 1} (\mathcal{O}/p^j\mathcal{O})[Y^{\pm 1}], \qquad R_0 = R/pR \cong k_0[Y^{\pm 1}].
\]
Concretely, an element of $R$ is a formal series $\sum_{\gamma \in \mathbb{Z}^\ell} r_\gamma Y^\gamma$ ($r_\gamma \in \mathcal{O}$) such that for each $j \ge 1$, only finitely many coefficients $r_\gamma$ are nonzero modulo $p^j$. From this description, multiplication by $p$ on $R$ is injective and the kernel of the reduction map $R \to R_0$ is $pR$ (dividing each coefficient in the kernel by $p$ shifts the finiteness condition from $j + 1$ to $j$). Moreover, $R_0 = k_0[Y^{\pm 1}]$ is an integral domain, and any element of $R$ whose image in $R_0$ is a unit is invertible in $R$ by a geometric series in $p$.

We first lift the factorization \eqref{eq:Pbar-factor} in $R_0[x]$ to $R[x]$. Set $D_* = (x - c)^e$ and $Q_* = \overline{Q} \in k_0[x] \subseteq R_0[x]$, and let $b = \deg Q_*$. If $b = 0$, take $D = P \in R[x]$ and $Q = 1$. If $b \ge 1$, since $D_*$ and $Q_*$ are coprime monic polynomials over the field $k_0$, they satisfy a B\'ezout identity over $k_0[x] \subseteq R_0[x]$, so $Q_*$ is invertible modulo $D_*$ in $R_0[x]$. Start with arbitrary monic lifts $D_1, Q_1 \in R[x]$ of $D_*, Q_*$ of degrees $e$ and $b$. Given monic lifts $D_j, Q_j \in R[x]$ of degrees $e, b$ with $P - D_j Q_j \in p^j R[x]$, let $E_j \in R_0[x]$ be the reduction of $(P - D_j Q_j)/p^j$; notice $\deg E_j < e + b$ because both $P$ and $D_j Q_j$ are monic of degree $e + b$. Using monic division by $D_*$ in $R_0[x]$, let $A_j \in R_0[x]$ ($\deg A_j < e$) be the remainder of $E_j Q_*^{-1}$ modulo $D_*$, so $D_* \mid (E_j - A_j Q_*)$ in $R_0[x]$; put $B_j = (E_j - A_j Q_*)/D_* \in R_0[x]$, which satisfies $\deg B_j < b$ and $A_j Q_* + B_j D_* = E_j$. Choosing lifts $\widetilde{A}_j, \widetilde{B}_j \in R[x]$ of the same degrees and setting $D_{j+1} = D_j + p^j \widetilde{A}_j$ and $Q_{j+1} = Q_j + p^j \widetilde{B}_j$ yields $P - D_{j+1}Q_{j+1} \in p^{j+1}R[x]$. Notice that this lifting step never divides by $e$. Passing to the $p$-adic limit in $R[x]$ produces monic polynomials $D, Q \in R[x]$ with $P = DQ$, $\deg D = e$, and $D \bmod p = (x - c)^e$.

Now form the $R$-algebra $\mathcal{A} = R[x]/(D)$, which is a free $R$-module of rank $e$ with basis $1, \alpha, \dots, \alpha^{e-1}$, where $\alpha$ is the class of $x$. Because $D(0) \equiv (-c)^e \neq 0 \pmod p$, $D(0)$ is a unit in $R$, hence $\alpha \in \mathcal{A}^\times$. Sending $x \mapsto \alpha$ and $\eta \mapsto \widetilde{\xi}$ while keeping $Y$ fixed defines a ring homomorphism $\mathcal{B} \to \mathcal{A}$, since $D \mid P$ in $R[x]$ and $\widetilde{\xi}^m = 1$. Let $u_0, v_0 \in \mathcal{A}$ be the images of $U, V'$. For any $w \in \mathcal{A}$, write $N(w) \in R$ for the determinant of multiplication by $w$ on the free $R$-module $\mathcal{A}$ of rank $e$. Multiplicativity of determinants gives
\begin{equation}\label{eq:norm-prod}
N(u_0)N(v_0) = N(p^a m) = p^{ae} m^e \quad \text{in } R.
\end{equation}
Reducing modulo $p$ identifies $\mathcal{A}/p\mathcal{A}$ with $R_0[\varepsilon]/(\varepsilon^e)$, where $\varepsilon = \overline{\alpha} - c$. In the $R_0$-basis $1, \varepsilon, \dots, \varepsilon^{e-1}$, the image $\overline{u}_0$ has the form $\rho(U) + \varepsilon w'$ for some $w'$, so multiplication by $\overline{u}_0$ is lower triangular with constant diagonal $\rho(U)$. Since determinants commute with base change $R \to R_0$, we obtain
\begin{equation}\label{eq:norm-red}
\overline{N(u_0)} = \rho(U)^e \quad \text{in } R_0,
\end{equation}
without requiring separability or a field extension.

Suppose $\rho(U) \neq 0$ in the integral domain $R_0$. By \eqref{eq:norm-red}, $\overline{N(u_0)} = \rho(U)^e \neq 0$ in $R_0$. Put $w_0 = N(v_0) \in R$. Inductively, for $0 \le j < ae$, if $N(u_0)w_j = p^{ae-j} m^e$ in $R$, reducing modulo $p$ gives $\overline{N(u_0)}\,\overline{w}_j = 0$ in the domain $R_0$, forcing $\overline{w}_j = 0$, that is, $w_j = p w_{j+1}$ for some $w_{j+1} \in R$. Cancelling $p$ via its injectivity on $R$ yields $N(u_0)w_{j+1} = p^{ae-j-1} m^e$. After $ae$ steps starting from \eqref{eq:norm-prod}, we obtain $N(u_0)w_{ae} = m^e$ in $R$. Reducing modulo $p$ and applying \eqref{eq:norm-red} gives $\rho(U)^e \overline{w}_{ae} = \overline{m}^e \in k_0^\times$ (as $p \nmid m$). Therefore $\rho(U)$ is a unit of $R_0 = k_0[Y^{\pm 1}]$.
\end{proof}

\begin{remark}\label{rem:localization}
Lemma~\ref{lem:repeated-root} can also be proved directly by localization without $p$-adic completion. Choose $\theta \in k_0$ with $k_0 = \mathbb{F}_p(\theta)$, let $F \in \mathbb{Z}[t]$ be a monic lift of its minimal polynomial over $\mathbb{F}_p$, and set $O' = \mathbb{Z}[t]/(F)$, so $O'$ is free over $\mathbb{Z}$ and $O'/pO' \cong k_0$. Because $P(x, Y)$ and $\eta^m - 1$ are monic, $\mathcal{B}' = O'[Y^{\pm 1}][x, \eta]/(P, \eta^m - 1)$ is a free $O'[Y^{\pm 1}]$-module on which multiplication by $p$ is injective. Choose $\delta \in O'[x, \eta]$ lifting $\overline{\delta} = \overline{Q}(x)(\eta^m - 1)/(\eta - \xi) \in k_0[x, \eta]$, and localize to $C = \mathcal{B}'[1/\delta]$. Multiplication by $p$ remains injective on $C$. In $C/pC$, inverting $\overline{\delta}$ forces $(x - c)^e = 0$ and $\eta = \xi$, whereas at $x = c, \eta = \xi$ the element $\overline{\delta}$ evaluates to $\overline{Q}(c)m\xi^{m-1} \in k_0^\times$; thus $C/pC \cong k_0[Y^{\pm 1}][\varepsilon]/(\varepsilon^e)$ with $x \equiv c + \varepsilon$ and $\eta \equiv \xi$. If $\rho(U) \neq 0$, then $\overline{U} = \rho(U) + \varepsilon w'$ is a non-zero-divisor in $C/pC$ (multiplying the lowest nonzero $\varepsilon$-degree term by $\rho(U)$ in the domain $k_0[Y^{\pm 1}]$). Reducing $UV' = p^a m$ modulo $p$ forces $V' \in pC$, and cancelling $p$ in $C$ exactly $a$ times yields $UV_a = m$. Reducing modulo $p$ and setting $\varepsilon = 0$ then gives $\rho(U)\overline{V}_a|_{\varepsilon=0} = \overline{m} \in k_0^\times$, proving that $\rho(U)$ is a unit of $k_0[Y^{\pm 1}]$.
\end{remark}

\begin{proposition}\label{prop:not-odd}
The prime $p$ selected in Lemma~\ref{lem:choose-q} cannot be odd.
\end{proposition}

\begin{proof}
For each $s \in \mathbb{Z}_m$, define in $\mathcal{B}$ the elements
\[
U_s = \sum_{(u,v) \in \mathbb{Z}_q \times \mathbb{Z}_m} f_{u,v}(x, Y)\eta^{sv}, \qquad V_s = \sum_{(u,v) \in \mathbb{Z}_q \times \mathbb{Z}_m} f_{u,v}(x, Y)^{-1}\eta^{-sv},
\]
where $f_{u,v}(x, Y) = x^{b_{u,v}} Y^{\beta_{u,v}} \in \mathcal{B}^\times$. Since $\eta^m = 1$ and $P(x, Y) = 0$ in $\mathcal{B}$, the map $(u, v) \mapsto \eta^{sv}$ is a homomorphism $\Gamma \to \mathcal{B}^\times$ and $R_h(f) = 0$ in $\mathcal{B}$ for all $0 \neq h \in \Gamma$ by \eqref{eq:specialized}. Lemma~\ref{lem:autocorr}(1) therefore gives $U_s V_s = n = p^a m$ in $\mathcal{B}$. By Lemma~\ref{lem:repeated-root},
\begin{equation}\label{eq:Ls}
L_s(Y) = \rho(U_s) = \sum_{(u,v) \in \mathbb{Z}_q \times \mathbb{Z}_m} c^{b_{u,v}} Y^{\beta_{u,v}} \xi^{sv} \in k_0[Y^{\pm 1}]
\end{equation}
is either zero or a unit of $k_0[Y^{\pm 1}]$, that is, zero or a nonzero scalar monomial.

For any $w \in \mathcal{U} = \mathbb{Z}_q^\times$, the bijection $(u, v) \mapsto (wu, v)$ of $\mathbb{Z}_q \times \mathbb{Z}_m$ preserves $b_{u,v}$ and $\xi^{sv}$ while mapping $\beta_{u,v}$ to $\sigma_w \beta_{u,v}$ in $\mathbb{Z}^\ell$. After collecting like monomials in \eqref{eq:Ls}, the coefficients of $Y^\gamma$ and $Y^{\sigma_w \gamma}$ in $L_s(Y)$ are therefore identical for every $\gamma \in \mathbb{Z}^\ell$ and every $w \in \mathcal{U}$. If $L_s(Y) \neq 0$, its support in $\mathbb{Z}^\ell$ consists of a single exponent $\gamma$, which must then satisfy $\sigma_w \gamma = \gamma$ for all $w \in \mathcal{U}$, and in particular for all $w \in H$. Because every $\beta_{u,v}$ represents an element of $W$ and $W^H = 0$, the only $H$-invariant vector in $W$ is $0$. Hence $\gamma = 0$, so $L_s(Y) \in k_0$ is a constant for every $s \in \mathbb{Z}_m$.

Applying Fourier inversion over $\mathbb{Z}_m$ (valid since $p \nmid m$) to \eqref{eq:Ls} yields
\[
\sum_{u \in \mathbb{Z}_q} c^{b_{u,v}} Y^{\beta_{u,v}} = \frac{1}{m}\sum_{s \in \mathbb{Z}_m} L_s(Y)\xi^{-sv} \in k_0 \qquad (v \in \mathbb{Z}_m).
\]
Choose a row $v \in \mathbb{Z}_m$ with $\beta_{1,v} \neq 0$. In the sum on the left-hand side, all nonunits $u \in p\mathbb{Z}_q$ have $\beta_{u,v} = 0$ and contribute only scalar constants in $k_0$, whereas the units $u \in \mathcal{U}$ have nonzero exponents forming the orbit $\Omega_v$ and contribute
\[
g_v c^{b_{1,v}} \sum_{\gamma \in \Omega_v} Y^\gamma.
\]
Since $c \in k_0^\times$ and $p \nmid g_v$ by \eqref{eq:p-not-div-gv}, every monomial $Y^\gamma$ ($\gamma \in \Omega_v \subseteq \mathbb{Z}^\ell \setminus \{0\}$) has nonzero coefficient $g_v c^{b_{1,v}} \in k_0^\times$, contradicting that the entire sum lies in $k_0$.
\end{proof}

\subsection{Elimination of the prime two}\label{subsec:prime-two}

It remains to rule out $p = 2$, so suppose $q = 2^a \parallel n$. Since $\mathbb{Z}_2^\times$ is trivial while $H$ acts nontrivially on $V$, we have $a \ge 2$ and $q \ge 4$. Here $H = \{1, \tau\}$ has order $2$ with generator $\tau = 1 + q/2 \in \mathbb{Z}_q^\times$. Because $W^H = 0$, the operator $I + \sigma_\tau$ vanishes on $W$, which means
\begin{equation}\label{eq:p2-beta}
\beta_{\tau u, v} = -\beta_{u,v} \quad (u \in \mathbb{Z}_q,\ v \in \mathbb{Z}_m), \qquad \beta_{u,v} = 0 \quad (\text{for all even } u \in \mathbb{Z}_q).
\end{equation}

\begin{lemma}\label{lem:P1Y-width}
The specialized Laurent polynomial $P(1, Y) \in \mathbb{Z}[Y^{\pm 1}]$ has at least two distinct monomials in $Y$.
\end{lemma}

\begin{proof}
Consider the shift $h = (q/2, 0) \in \mathbb{Z}_q \times \mathbb{Z}_m$. For odd $u \in \mathbb{Z}_q$, we have $u + q/2 \equiv (1 + q/2)u = \tau u \pmod q$, so $b_{u+q/2, v} = b_{\tau u, v} = b_{u,v}$ and $\beta_{u+q/2, v} = -\beta_{u,v}$ by \eqref{eq:p2-beta}. For even $u \in \mathbb{Z}_q$, both $u$ and $u + q/2$ are even, so $\beta_{u+q/2, v} = \beta_{u,v} = 0$. Substituting these relations into $R_h(f)$ gives
\begin{equation}\label{eq:Rh-p2}
R_h(f)(x, Y) = \sum_{\substack{u \in \mathbb{Z}_q \text{ odd}\\ v \in \mathbb{Z}_m}} Y^{-2\beta_{u,v}} + \sum_{\substack{u \in \mathbb{Z}_q \text{ even}\\ v \in \mathbb{Z}_m}} x^{b_{u+q/2, v} - b_{u,v}}.
\end{equation}
Since $W \neq 0$, at least one odd position $(u, v)$ satisfies $\beta_{u,v} \neq 0$, so $-2\beta_{u,v} \neq 0$ occurs in \eqref{eq:Rh-p2} with a positive integer coefficient independent of $x$.

We first observe that $P(x, Y)$ involves at least two distinct $Y$-exponents. Indeed, if $P(x, Y)$ involved only a single $Y$-exponent, then monicity of $P$ in $x$ would force that exponent to be $0$, so $P \in \mathbb{Z}[x]$. Since $P \mid R_h(f)$ in $\mathbb{Z}[Y^{\pm 1}][x^{\pm 1}]$, $P(x)$ would divide every $Y$-coefficient of $R_h(f)$ in $\mathbb{Z}[x^{\pm 1}]$, and in particular would divide the positive integer coefficient of $Y^{-2\beta_{u,v}}$ ($\beta_{u,v} \neq 0$). However, a monic polynomial $P \in \mathbb{Z}[x]$ of positive degree with $P(0) = \pm 1$ involves at least two distinct powers of $x$ and cannot divide a nonzero constant integer in $\mathbb{Z}[x^{\pm 1}]$.

Now choose an integer linear functional $\psi \colon \mathbb{Z}^\ell \to \mathbb{Z}$ separating two distinct $Y$-exponents occurring in $P(x, Y)$. For any nonzero Laurent polynomial $A(x, Y) \in \mathbb{Z}[Y^{\pm 1}][x^{\pm 1}]$, define its $\psi$-width $w_\psi(A) \ge 0$ to be the maximum value of $\psi(\gamma)$ minus the minimum value of $\psi(\gamma)$ over all $Y$-exponents $\gamma$ appearing in $A$ with nonzero coefficient in $\mathbb{Z}[x^{\pm 1}]$ (assigning weight $0$ to $x$). Because $\mathbb{Z}[Y^{\pm 1}][x^{\pm 1}]$ is an integral domain, the highest-weight and lowest-weight homogeneous parts of two nonzero factors multiply without vanishing, so $w_\psi$ is additive under multiplication. Write $R_h(f) = P Q_1$ in $\mathbb{Z}[Y^{\pm 1}][x^{\pm 1}]$, so $w_\psi(R_h(f)) = w_\psi(P) + w_\psi(Q_1)$ with $w_\psi(P) \ge 1$. Evaluating \eqref{eq:Rh-p2} at $x = 1$ yields a sum of monomials in $Y$ with strictly positive coefficients for every $Y$-exponent in the support of $R_h(f)$ (the second sum in \eqref{eq:Rh-p2} contributes $qm/2 > 0$ to $Y^0$, and the first sum has positive integer coefficients independent of $x$). Thus $R_h(f)(1, Y) \neq 0$ and $w_\psi(R_h(f)(1, Y)) = w_\psi(R_h(f))$. Consequently, $P(1, Y) \neq 0$ and $Q_1(1, Y) \neq 0$. Since specializing $x = 1$ cannot introduce new $Y$-exponents into either factor, $w_\psi(P(1, Y)) \le w_\psi(P)$ and $w_\psi(Q_1(1, Y)) \le w_\psi(Q_1)$. Additivity $w_\psi(R_h(f)(1, Y)) = w_\psi(P(1, Y)) + w_\psi(Q_1(1, Y))$ forces equality in both bounds, giving $w_\psi(P(1, Y)) = w_\psi(P) \ge 1$. Hence $P(1, Y)$ has at least two distinct $Y$-exponents.
\end{proof}

\begin{proposition}\label{prop:not-two}
The prime $p$ selected in Lemma~\ref{lem:choose-q} cannot be $2$.
\end{proposition}

\begin{proof}
By Lemma~\ref{lem:P1Y-width}, the support of $P(1, Y)$ in $\mathbb{Z}^\ell$ contains at least two distinct vectors. Choose an integer vector $\kappa = (\kappa_1, \dots, \kappa_\ell) \in \mathbb{Z}^\ell$ whose dot products $\kappa \cdot \gamma$ take pairwise distinct values on all exponents $\gamma$ in the finite support of $P(1, Y)$ (for instance, $\kappa = (1, N, \dots, N^{\ell-1})$ for a sufficiently large integer $N$). Under the monomial substitution $Y_i = z^{\kappa_i}$ ($1 \le i \le \ell$), no cancellation occurs among the terms of $P(1, Y)$, yielding a univariate Laurent polynomial $P(1, z^{\kappa_1}, \dots, z^{\kappa_\ell}) \in \mathbb{Z}[z^{\pm 1}]$ with at least two distinct powers of $z$. Factoring out its lowest power of $z$ produces a nonconstant polynomial in $\mathbb{C}[z]$ with nonzero constant term, which therefore has a root $z_0 \in \mathbb{C}^\times$. Setting $y = (z_0^{\kappa_1}, \dots, z_0^{\kappa_\ell}) \in (\mathbb{C}^\times)^\ell$ gives $P(1, y) = 0$.

Put $d_{u,v} = f_{u,v}(1, y) = y^{\beta_{u,v}} \in \mathbb{C}^\times$ for $(u, v) \in \mathbb{Z}_q \times \mathbb{Z}_m$. By \eqref{eq:p2-beta}, we have $d_{u,v} = 1$ for even $u$, while for every $u \in \mathbb{Z}_q$ we have $d_{u,v}^{-1} = y^{-\beta_{u,v}} = y^{\beta_{\tau u, v}} = d_{\tau u, v}$. Because $q = 2^a \ge 4$, the element $\tau = 1 + q/2$ is odd, so the bijection $(u, v) \mapsto (\tau u, v)$ of $\mathbb{Z}_q \times \mathbb{Z}_m$ preserves parity of $u$. Applying this change of variables shows that for both the trivial character $\chi_+(u, v) = 1$ and the parity character $\chi_-(u, v) = (-1)^u$ (noting $\chi_-(-u, -v) = (-1)^{-u} = (-1)^u$), the two factors on the left-hand side of \eqref{eq:ring-fourier} are identical:
\[
\sum_{u,v} d_{u,v}^{-1} = \sum_{u,v} d_{\tau u, v} = \sum_{u,v} d_{u,v}, \qquad \sum_{u,v} d_{u,v}^{-1}(-1)^{-u} = \sum_{u,v} d_{\tau u, v}(-1)^u = \sum_{u,v} d_{u,v}(-1)^u.
\]
Since $P(1, y) = 0$, equation \eqref{eq:specialized} gives $R_h(d) = 0$ for all $0 \neq h \in \Gamma$. Note that this algebraic identity requires no unit-modulus condition on $d_{u,v}$. Writing
\[
B_+ = \sum_{(u,v) \in \mathbb{Z}_q \times \mathbb{Z}_m} d_{u,v}, \qquad B_- = \sum_{(u,v) \in \mathbb{Z}_q \times \mathbb{Z}_m} (-1)^u d_{u,v},
\]
Lemma~\ref{lem:autocorr}(1) yields $B_+^2 = n$ and $B_-^2 = n$, so $B_+ \in \{\pm\sqrt{n}\}$ and $B_- \in \{\pm\sqrt{n}\}$. On the other hand, adding $B_+$ and $B_-$ cancels all odd-$u$ terms and uses $d_{u,v} = 1$ at the $n/2$ even-$u$ positions to give
\[
B_+ + B_- = 2\sum_{\substack{u \in \mathbb{Z}_q \text{ even}\\ v \in \mathbb{Z}_m}} d_{u,v} = 2 \cdot \frac{n}{2} = n.
\]
Taking absolute values gives $n = |B_+ + B_-| \le |B_+| + |B_-| = 2\sqrt{n}$, whence $n \le 4$. However, for $2 \le n \le 4$, every unit in $\mathbb{Z}_n^\times$ is $\pm 1$. Since $\lambda_{-j} = \lambda_j$ for all $j \in \mathbb{Z}_n$, every automorphism in $G$ fixes every eigenvalue, contradicting our standing hypothesis that $G$ acts nontrivially on $V$.
\end{proof}

\subsection{Proof of Theorem~\ref{thm:main}}\label{subsec:main-proof}

We assemble the results above to prove Theorem~\ref{thm:main} in five steps.

\emph{Step 1: Integrality.} Suppose that $X = \Cay(\mathbb{Z}_n, S)$ ($n \ge 2$) admits instantaneous uniform mixing at time $t > 0$. If some cyclotomic automorphism $\sigma_w \in G$ moved an eigenvalue of $X$, Lemma~\ref{lem:choose-q} would yield a prime power $q = p^a \parallel n$ whose subgroup $H$ acts nontrivially on $V$, which is impossible for odd $p$ by Proposition~\ref{prop:not-odd} and impossible for $p = 2$ by Proposition~\ref{prop:not-two}. Therefore $\lambda_{wj} = \lambda_j$ for every $w \in \mathbb{Z}_n^\times$ and every $j \in \mathbb{Z}_n$. By Lemma~\ref{lem:galois-basic}(2), every eigenvalue $\lambda_j$ is an integer, so $X$ is integral and $wS = S$ for every $w \in \mathbb{Z}_n^\times$.

\emph{Step 2: Divisibility restriction on $n$.} Let $q = p^a \parallel n$ be any exact prime-power divisor of $n$, put $m = n/q$, and identify $\mathbb{Z}_n$ with $\mathbb{Z}_q \times \mathbb{Z}_m$. Consider the nonzero shift $h = (q/p, 0) \in \mathbb{Z}_q \times \mathbb{Z}_m$. We claim that for every $u \in \mathbb{Z}_q \setminus \{0, -q/p\}$, the elements $u$ and $u + q/p$ have the same greatest common divisor with $q$. Indeed, if $p^{a-1} \nmid u$, then adding $q/p = p^{a-1}$ preserves the $p$-adic valuation of $u$, which is strictly less than $a - 1$; if $p^{a-1} \mid u$ and $u \notin \{0, -p^{a-1}\}$, then $u = c p^{a-1}$ with $1 \le c \le p - 2$, so both $c$ and $c + 1$ are coprime to $p$ and both $u$ and $u + p^{a-1}$ have $p$-adic valuation $a - 1$. Consequently, for each of the $q - 2$ elements $u \in \mathbb{Z}_q \setminus \{0, -q/p\}$, there exists a unit $w_u \in \mathbb{Z}_q^\times$ such that $u + q/p = w_u u$ in $\mathbb{Z}_q$. Extending $w_u$ by the identity unit $1 \in \mathbb{Z}_m^\times$ gives a unit of $\mathbb{Z}_n$ mapping $(u, v)$ to $(u + q/p, v)$ for every $v \in \mathbb{Z}_m$. Since $X$ is integral, Lemma~\ref{lem:galois-basic}(2) yields $\lambda_{(u,v)+h} = \lambda_{u,v}$ for all $u \in \mathbb{Z}_q \setminus \{0, -q/p\}$ and all $v \in \mathbb{Z}_m$. Thus $C_h \ge (q - 2)m$. Combining this with \eqref{eq:Ch-bound} gives
\[
(q - 2)m \le C_h \le \frac{n}{2} = \frac{qm}{2},
\]
which implies $q \le 4$. Since this holds for every prime power $q \parallel n$, we obtain $n \mid 12$. Because $n \ge 2$, the only possible orders are $n \in \{2, 3, 4, 6, 12\}$.

\emph{Step 3: Exclusion of order six.} Suppose $n = 6$, and identify $\mathbb{Z}_6$ with $\mathbb{Z}_2 \times \mathbb{Z}_3$. Since $wS = S$ for all $w \in \mathbb{Z}_6^\times$ and $0 \notin S$, the set $S$ is a union of the three nonzero unit orbits $\{(1, 0)\}$, $\{(0, 1), (0, 2)\}$, and $\{(1, 1), (1, 2)\}$. Let $a, b, c \in \{0, 1\}$ be the indicators of whether these three orbits belong to $S$, respectively. Using product characters of $\mathbb{Z}_2 \times \mathbb{Z}_3$ and $\zeta_3 + \zeta_3^2 = -1$ (so $\sum_{y' \in \{1,2\}} \zeta_3^{yy'} = 3\mathbf{1}_{y=0} - 1$), the eigenvalues are
\[
\lambda_{x,y} = a(-1)^x + \bigl(b + c(-1)^x\bigr)(3\mathbf{1}_{y=0} - 1) \qquad (x \in \mathbb{Z}_2,\ y \in \mathbb{Z}_3).
\]
For the shift $h = (1, 0)$, pairing $(0, y)$ with $(1, y)$ gives $\lambda_{1,y} - \lambda_{0,y} = -2a - 2c(3\mathbf{1}_{y=0} - 1)$, which equals $-2(a + 2c)$ at $y = 0$ and $-2(a - c)$ at $y \in \{1, 2\}$. For the shift $h = (0, 1)$, at each fixed $x \in \mathbb{Z}_2$ the three differences $\lambda_{x, y+1} - \lambda_{x, y}$ ($y \in \mathbb{Z}_3$) are $0$ and $\pm 3(b + c(-1)^x)$. Dividing the real parts of \eqref{eq:mixing-crit} at $h = (1, 0)$ and $h = (0, 1)$ by $2$ gives
\begin{align}
\cos\bigl(2t(a + 2c)\bigr) + 2\cos\bigl(2t(a - c)\bigr) &= 0, \label{eq:n6-1}\\
1 + 2\cos(3tb)\cos(3tc) &= 0, \label{eq:n6-2}
\end{align}
where \eqref{eq:n6-2} uses $\cos(3t(b + c)) + \cos(3t(b - c)) = 2\cos(3tb)\cos(3tc)$.

If $a = c$, the left-hand side of \eqref{eq:n6-1} equals $\cos(6ta) + 2 \ge 1 > 0$, impossible. If $(a, c) = (1, 0)$, then \eqref{eq:n6-1} reduces to $3\cos(2t) = 0$, so $\cos(2t) = 0$, $2t$ is an odd multiple of $\pi/2$, and $|\cos(3t)| = 1/\sqrt{2}$; on the other hand, \eqref{eq:n6-2} becomes $1 + 2\cos(3tb) = 0$, forcing $b = 1$ and $\cos(3t) = -1/2$, a contradiction. If $(a, c) = (0, 1)$, then \eqref{eq:n6-2} becomes $1 + 2\cos(3tb)\cos(3t) = 0$; here $b = 1$ would give $1 + 2\cos^2(3t) \ge 1 > 0$, so $b = 0$ and $\cos(3t) = -1/2$, whence $\cos(6t) = 2\cos^2(3t) - 1 = -1/2$. Put $v = \cos(2t)$. From \eqref{eq:n6-1} with $(a, c) = (0, 1)$ we have $\cos(4t) + 2\cos(2t) = 2v^2 + 2v - 1 = 0$, while the triple-angle identity $\cos(6t) = 4v^3 - 3v$ gives $4v^3 - 3v = -1/2$. Substituting $2v^2 = 1 - 2v$ yields
\[
-\frac{1}{2} = 4v^3 - 3v = 2v(1 - 2v) - 3v = -4v^2 - v = 2(2v - 1) - v = 3v - 2,
\]
so $v = 1/2$. However, $v = 1/2$ gives $2v^2 + 2v - 1 = 1/2 \neq 0$, a contradiction. Hence $n \neq 6$.

\emph{Step 4: Exclusion of order twelve.} Suppose $n = 12$, and identify $\mathbb{Z}_{12}$ with $\mathbb{Z}_4 \times \mathbb{Z}_3$. Write $a_{x,y} = \mathrm{e}^{\mathrm{i}t\lambda_{x,y}}$ for $(x, y) \in \mathbb{Z}_4 \times \mathbb{Z}_3$. Unit invariance Lemma~\ref{lem:galois-basic}(2) under $\mathbb{Z}_4^\times \times \mathbb{Z}_3^\times$ gives $\lambda_{1,y} = \lambda_{3,y}$ for all $y \in \mathbb{Z}_3$ and $\lambda_{x,1} = \lambda_{x,2}$ for all $x \in \mathbb{Z}_4$. Consider the shift $h = (2, 0)$. For every odd $x \in \{1, 3\}$ and every $y \in \mathbb{Z}_3$, we have $x + 2 \equiv -x \pmod 4$, so $\lambda_{x+2, y} = \lambda_{x, y}$. This accounts for $6 = n/2$ coincidences, so $C_h \ge 6$. By Lemma~\ref{lem:autocorr}(3), $C_h = 6$ and each of the six remaining positions (with $x \in \{0, 2\}$) must satisfy $a_{x+2, y} a_{x,y}^{-1} = -1$, that is,
\begin{equation}\label{eq:n12-sign}
a_{2,y} = -a_{0,y} \qquad (y \in \mathbb{Z}_3).
\end{equation}
Let $b, c \in \{0, 1\}$ indicate whether the unit orbits of $(1, 0)$ (size $2$) and $(1, 1)$ (size $4$) are contained in $S$, respectively. In the character sum for $\lambda_{x,1}$ at $x \in \{0, 2\}$, any element $(s_1, s_2) \in S$ with $s_1 \in \{0, 2\}$ satisfies $\mathrm{i}^{0 \cdot s_1} = \mathrm{i}^{2 s_1} = 1$ and cancels in the difference $\lambda_{0,1} - \lambda_{2,1}$. Only the orbits of $(1, 0)$ and $(1, 1)$ have odd first coordinate, where $\mathrm{i}^{0 \cdot s_1} - \mathrm{i}^{2 s_1} = 1 - (-1) = 2$. Using $1 + 1 = 2$ on $\{(1,0),(3,0)\}$ and $\zeta_3 + \zeta_3^{-1} = -1$ on $\{(1,1),(1,2),(3,1),(3,2)\}$, we obtain
\[
\lambda_{0,1} - \lambda_{2,1} = 2\bigl(2b + 2c(\zeta_3 + \zeta_3^{-1})\bigr) = 4(b - c).
\]
By \eqref{eq:n12-sign} for $y = 1$, we have $\mathrm{e}^{4\mathrm{i}t(b-c)} = a_{0,1}a_{2,1}^{-1} = -1$. Since $b, c \in \{0, 1\}$, this forces $b - c = \pm 1$ and hence $4t \in (2\mathbb{Z} + 1)\pi$, so $t$ is an odd multiple of $\pi/4$.

On the other hand, evaluating the transition amplitude \eqref{eq:U0x} at the character $(x, y) \mapsto \mathrm{i}^x$ (corresponding to vertex $(1, 0) \in \mathbb{Z}_4 \times \mathbb{Z}_3$) and using uniform mixing $|U(t)_{0,(1,0)}| = 1/\sqrt{12}$ gives
\[
\sqrt{12} = \left|\sum_{x \in \mathbb{Z}_4}\sum_{y \in \mathbb{Z}_3} a_{x,y}\mathrm{i}^x\right|.
\]
At $x = 1$ and $x = 3$, unit invariance gives $a_{1,y} = a_{3,y}$, so $a_{1,y}\mathrm{i} + a_{3,y}\mathrm{i}^3 = 0$. At $x = 0$ and $x = 2$, equation \eqref{eq:n12-sign} gives $a_{0,y} + a_{2,y}\mathrm{i}^2 = a_{0,y} - a_{2,y} = 2a_{0,y}$. Together with $a_{0,2} = a_{0,1}$, the sum simplifies to
\[
\sqrt{12} = 2|a_{0,0} + a_{0,1} + a_{0,2}| = 2|a_{0,0} + 2a_{0,1}|.
\]
Dividing by $2$, squaring both sides, and using $|a_{0,0}| = |a_{0,1}| = 1$ gives
\[
3 = |1 + 2a_{0,1}a_{0,0}^{-1}|^2 = 1 + 4 + 4\RePart(a_{0,1}a_{0,0}^{-1}),
\]
so $\RePart(a_{0,1}a_{0,0}^{-1}) = -1/2$. A complex number of modulus $1$ with real part $-1/2$ is a primitive cube root of unity, hence has multiplicative order $3$. Yet $a_{0,1}a_{0,0}^{-1} = \mathrm{e}^{\mathrm{i}t(\lambda_{0,1}-\lambda_{0,0})}$, where $\lambda_{0,1} - \lambda_{0,0} \in \mathbb{Z}$ by Step~1 and $t$ is an odd multiple of $\pi/4$, making $a_{0,1}a_{0,0}^{-1}$ an eighth root of unity. No eighth root of unity has order $3$, a contradiction. Thus $n \neq 12$.

\emph{Step 5: Classification for $n \in \{2, 3, 4\}$ and determination of mixing times.} By Steps~2--4, any connected simple circulant graph $X = \Cay(\mathbb{Z}_n, S)$ admitting instantaneous uniform mixing has $n \in \{2, 3, 4\}$. For $n = 2$ and $n = 3$, the only nonempty symmetric generating set avoiding $0$ is $\mathbb{Z}_n \setminus \{0\}$, yielding $K_2$ ($S = \{1\}$) and $K_3$ ($S = \{\pm 1\}$). For $n = 4$, a symmetric generating set avoiding $0$ must contain the generators $\{1, 3\} = \{\pm 1\}$, while the involution $2$ may be omitted or included; these two choices yield $C_4$ ($S = \{\pm 1\}$) and $K_4$ ($S = \{1, 2, 3\}$), respectively.

Conversely, on the complete graph $K_n$ ($n \ge 2$), the adjacency matrix is $A = J - I$, where $J$ is the $n \times n$ all-ones matrix. Since $J^2 = nJ$, we have
\[
U(t) = \mathrm{e}^{-\mathrm{i}t}\exp(\mathrm{i}tJ) = \mathrm{e}^{-\mathrm{i}t}\left(I + \frac{\mathrm{e}^{\mathrm{i}nt} - 1}{n}J\right).
\]
Every off-diagonal entry of $U(t)$ therefore has modulus $|\mathrm{e}^{\mathrm{i}nt} - 1|/n$. Because each row of the unitary matrix $U(t)$ has Euclidean norm $1$, all $n$ entries in a row have modulus $1/\sqrt{n}$ if and only if each of the $n - 1$ equal off-diagonal entries has squared modulus $1/n$, that is,
\[
\frac{2 - 2\cos(nt)}{n^2} = \frac{|\mathrm{e}^{\mathrm{i}nt} - 1|^2}{n^2} = \frac{1}{n},
\]
or equivalently $\cos(nt) = 1 - n/2$. For $n = 2$, this is $\cos(2t) = 0$, giving $t = \pi/4 + k\pi/2$. For $n = 3$, this is $\cos(3t) = -1/2$, giving $t = 2k\pi/3 \pm 2\pi/9$. For $n = 4$, this is $\cos(4t) = -1$, giving $t = \pi/4 + k\pi/2$.

Finally, $C_4$ is isomorphic to the Cartesian product $K_2 \mathbin{\square} K_2$, whose adjacency matrix is $A_{K_2} \otimes I + I \otimes A_{K_2}$ and whose transition matrix is the Kronecker square $U_{C_4}(t) = U_{K_2}(t) \otimes U_{K_2}(t)$. Taking entrywise squared moduli shows that if $K_2$ mixes uniformly at $t$, every entry of $U_{C_4}(t)$ has squared modulus $(1/2)(1/2) = 1/4$; conversely, if every entry of $U_{C_4}(t)$ has squared modulus $1/4$, summing $|U_{K_2}(t)_{u_1,v_1}|^2 |U_{K_2}(t)_{u_2,v_2}|^2 = 1/4$ over $v_2 \in \mathbb{Z}_2$ gives $|U_{K_2}(t)_{u_1,v_1}|^2 = 1/2$ by unitarity. Thus $C_4$ mixes uniformly at exactly the same times $t = \pi/4 + k\pi/2$ as $K_2$. Retaining $t > 0$ yields all mixing times in Table~\ref{tab:mixing-times}. Since graph isomorphisms conjugate $A$ by permutation matrices and preserve $|U(t)_{u,v}|^2$ up to vertex relabeling, this completes the proof of Theorem~\ref{thm:main}.

\section*{acknowledgments}

The authors acknowledge the use of ChatGPT Pro 6.3 Astra as an AI-assisted research tool
in exploring mathematical ideas, developing proof strategies, reviewing arguments, and
improving the exposition of this manuscript. The authors have independently examined
and verified the mathematical arguments and take full responsibility for the correctness and
integrity of the results presented in this paper.

\end{document}